\documentclass[11pt]{article}
\usepackage[a4paper,margin=24mm]{geometry}
\usepackage{amsmath,amssymb,amsthm,microtype}
\usepackage[hidelinks]{hyperref}
\newtheorem{theorem}{Theorem}
\newtheorem{proposition}{Proposition}
\newtheorem{corollary}{Corollary}
\newtheorem{lemma}{Lemma}
\newcommand{\N}{\mathbb N}
\newcommand{\Rr}{\mathcal R}
\newcommand{\Cyl}{\mathcal C}
\newcommand{\dom}{\operatorname{dom}}
\newcommand{\Ber}{\operatorname{Bernoulli}}
\title{\Large Asymmetric but Not Asymptotic Testability}
\author{Senhan Yao}
\date{\today}
\begin{document}
\maketitle
\vspace{-2em}
\begin{abstract}
We study the relations among different notions of hypothesis
testability for stationary ergodic processes.
We disprove the second implication in Ryabko's Conjecture~5.2
by showing that strong asymmetric testability does not imply
strong asymptotic testability.
The counterexample consists of two disjoint families of
finite-alphabet processes, all of which are factors of
i.i.d.\ processes.
For every prescribed significance level, there exists a test
that controls the type-I error at every sample size and
eventually rejects almost surely under every alternative.
Yet for any test that eventually accepts almost surely under
every null law, the supremum over all alternatives of the
probability of eventual acceptance is one.
We also prove that strong asymmetric testability always implies
weak asymptotic testability while retaining almost sure
convergence under every alternative.
Together, these results show that weak and strong
asymptotic testability can differ even for strongly
asymmetrically testable pairs of hypotheses,
strengthening the negative answer to the asymptotic
part of Ryabko's Conjecture~5.1.
\end{abstract}

\section{Statement}
Ryabko~\cite{ryabko} conjectured that, for stationary
ergodic processes, uniform testability implies asymmetric
testability, which in turn implies asymptotic testability
(Conjecture~5.2).
The first implication was established in~\cite{yao_uniform}.
We disprove the second.

The asymptotic part of Ryabko's Conjecture~5.1 was
previously disproved in~\cite{yao_weak} by constructing
two families of stationary ergodic binary processes that
are weakly but not strongly asymptotically testable.
Here we show that this separation persists even for
Borel families admitting strongly asymmetrically
consistent tests.

We use the strong notions in Definitions~5.2 and~5.3 of
\cite{ryabko}. Write $\N=\{1,2,\ldots\}$ and $\N_0=\N\cup\{0\}$.
A test at time $n$ is a map from $\mathcal X^n$ to $\{0,1\}$,
evaluated on the prefix $X_{1:n}$ of a single record, with $1$
denoting rejection. We equip the finite alphabet with the discrete
topology, the path space with the product topology, and its
probability laws with the weak topology.

\begin{theorem}\label{thm:main}
There exist disjoint Borel families $H_0,H_1$ of stationary ergodic
laws on $\mathcal X^{\N}$, where $\mathcal X=\{0,1\}^3$, with the
following properties. Each law is the one-sided restriction of a
factor of a two-sided i.i.d.\ process.
\begin{enumerate}
\item For every $\alpha\in(0,1)$ there are tests $\psi_n^\alpha$ such that
\[
 \sup_{P\in H_0} P(\psi_n^\alpha=1)\le\alpha\quad(n\ge1),
 \qquad Q(\psi_n^\alpha\to1)=1\quad(Q\in H_1).
\]
\item For every sequence of tests $\phi_n$ satisfying
$P(\phi_n\to0)=1$ for all $P\in H_0$, and every $\varepsilon>0$,
there exist $Q\in H_1$ and $N\in\N$ such that
\begin{equation}\label{eq:tail}
 Q\left(\bigcup_{n\ge N}\{\phi_n=1\}\right)\le\varepsilon.
\end{equation}
\end{enumerate}
In particular, strong asymmetric testability does not imply strong
asymptotic testability.
\end{theorem}

The distinction is between controlling rejection at each fixed time
and controlling the event of any rejection over an entire tail.
The construction uses rows of signals with geometrically decreasing
error bounds. A test at a fixed level needs only one row. To prove
\eqref{eq:tail}, we freeze one coordinate in a new row at each
step while bounding the increase in the supremum of the tail
rejection probability by a summable sequence.

\section{Weak asymptotic testability}
The obstruction in Theorem~\ref{thm:main} concerns almost sure
convergence under the null. We record the complementary implication
before proving the counterexample.

\begin{proposition}\label{prop:weak}
Strong asymmetric testability implies weak asymptotic testability
for stationary ergodic processes. More precisely, if $H_0,H_1$
satisfy part~1 of Theorem~\ref{thm:main}, there are tests $\phi_n$ with
\[
 P(\phi_n=1)\to0\quad(P\in H_0),\qquad
 Q(\phi_n\to1)=1\quad(Q\in H_1).
\]
\end{proposition}
\begin{proof}
Write $\psi_n^{(k)}$ for a test at level $2^{-k}$ from part~1,
viewed as a function of the first $n$ coordinates. With $T$ the
left shift, average the level-$1/4$ test over overlapping blocks:
\[
 V_m=\frac1m\sum_{t=0}^{m-1}\psi_m^{(2)}\circ T^t.
\]
Under $P\in H_0$, stationarity gives $\mathbb E_P V_m\le1/4$.
Since $|V_m\circ T-V_m|\le1/m$, the variable $\liminf_m V_m$
is invariant and hence almost surely constant. Fatou's lemma
bounds this constant by $1/4$.

Under $Q\in H_1$, let $g_j=\sup_{\ell\ge j}(1-\psi_\ell^{(2)})$.
Then $g_j\downarrow0$ almost surely. For each fixed $j$, Birkhoff's
theorem gives, almost surely,
\[
 \limsup_m(1-V_m)
 \le\lim_{m\to\infty}\frac1m\sum_{t=0}^{m-1}g_j\circ T^t
 =\mathbb E_Q g_j.
\]
Letting $j\to\infty$ on the common full-measure event gives
$V_m\to1$ by bounded convergence of the expectations.

Use the last low average to choose the level. Set
\[
 K_n=\max\bigl(\{1\}\cup\{m\in\N:2m-1\le n,\ V_m\le1/2\}\bigr),
 \qquad \phi_n=\psi_n^{(K_n)}.
\]
Each $V_m$ uses only the first $2m-1$ observations. Under every
null law $K_n\to\infty$ almost surely, so for each $L\in\N$,
\[
 P(\phi_n=1)\le P(K_n<L)+\sum_{k\ge L}2^{-k}.
\]
Let $n\to\infty$ and then $L\to\infty$. Under every alternative
$K_n$ eventually stabilizes almost surely, and all countably many
fixed-level tests converge to one on a common full-measure event.
\end{proof}

\begin{corollary}
There exist disjoint Borel families of stationary
ergodic laws on a finite alphabet that are weakly
but not strongly asymptotically testable.
Thus the asymptotic part of Ryabko's
Conjecture~5.1 is false.
\end{corollary}

\begin{proof}
Apply Proposition~\ref{prop:weak} to the families
in Theorem~\ref{thm:main}.
Part~1 yields weak asymptotic testability,
while part~2 rules out strong asymptotic
testability.
\end{proof}

\paragraph{Remark.}
For the families in Theorem~\ref{thm:main},
Proposition~\ref{prop:weak} gives a test that converges to zero
in probability under every null law and to one almost surely
under every alternative. These modes of convergence cannot be
interchanged. Indeed, if $\phi_n\to0$ almost surely under every
null law, \eqref{eq:tail} with $\varepsilon=1/2$ gives some
$Q\in H_1$ for which $Q(\phi_n=1)\le1/2$ for all sufficiently
large $n$, ruling out convergence to one in $Q$-probability.

\section{A finite-alphabet family}
Let $I=\N^2$, $p_k=2^{-k}$, and
$\Rr=\{1/m:m\in\N\}$. Give $D=\Rr\sqcup\{\star\}$ the discrete
topology and $\Theta=D^I$ the product topology. A coordinate
$c=(k,j)$ is ordinary if $\theta_c=r_c\in\Rr$ and frozen if
$\theta_c=\star$. Set
\[
 \Theta_0=\Rr^I,\qquad
 \Theta_1=\{\theta\in\Theta:
   \text{each row has exactly one frozen coordinate}\}.
\]

For each ordinary $c=(k,j)$ take independent i.i.d.\ sequences
$(R_t^c)_{t\in\mathbb Z}$ and $(Y_t^c)_{t\in\mathbb Z}$ with
respective laws $\Ber(r_c)$ and $\Ber(p_k)$ at each time. Put
\[
 T_t^c=\max\{s\le t:R_s^c=1\},\qquad Z_t^c=Y_{T_t^c}^c.
\]
All these maxima exist simultaneously almost surely since the
index set is countable and $r_c>0$. At a frozen coordinate put
$(R_t^c,Z_t^c)=(0,1)$ for all $t$. All ordinary coordinates use
independent random sources.

Independently take two-sided i.i.d.\ fair bits $B_t$. Let $L_t$
be the number of consecutive zeros ending at $t$, with $L_t=0$
when $B_t=1$. Since $\Pr(L_t\ge h)=2^{-h}$ for $h\in\N$,
all $L_t$ and all ordinary $T_t^c$ are finite simultaneously
almost surely. On the shift-invariant null set where this fails,
define the output to be a fixed constant sequence.
Fix a bijection $e:\N_0\to I$ and set
\[
 C_t=e(L_t),\qquad X_t=(B_t,R_t^{C_t},Z_t^{C_t}),\qquad
 q_{e(\ell)}=\Pr(C_t=e(\ell))=2^{-\ell-1}.
\]
Write $P_\theta$ for the law of $(X_t)_{t\ge1}$ and
$H_i=\{P_\theta:\theta\in\Theta_i\}$. For fixed $\theta$, the vectors
consisting of $B_t$ and all ordinary pairs $(R_t^c,Y_t^c)$ are
i.i.d.\ over $t$. The construction is measurable and commutes with
the shift almost surely. Thus the joint process of visits, marks
and states is stationary ergodic, as is its observed factor.

\paragraph{Continuity and measurability.}
For any finite $F\subset I$, parameters agreeing on $F$ admit a
coupling using the same bits and the same processes on $F$. Thus
\begin{equation}\label{eq:couple}
 d_{\mathrm{TV}}(P_\theta^{1:m},P_{\theta'}^{1:m})
 \le \Pr(\exists\,t\in\{1,\ldots,m\}:C_t\notin F)
 \le m\sum_{c\notin F}q_c,
\end{equation}
where the superscript denotes the first $m$ observations.
Since $\sum_c q_c=1$, the bound can be made arbitrarily small
by enlarging $F$ for fixed $m$. This gives continuity of all
finite-dimensional probabilities and hence weak continuity
on the compact finite-alphabet path space.

For $c=e(\ell)$, conditional on $(B_1,\ldots,B_{\ell+1})=(1,0^\ell)$,
the probability that the second component of $X_{\ell+1}$ equals
one is $r_c$ for an ordinary coordinate and zero for a frozen one.
Thus the law map is injective. The two parameter classes are Borel
in the Polish space $\Theta$ since their definitions involve only
countable unions and intersections of coordinate conditions.
The Lusin--Souslin theorem now gives disjoint Borel images.

\section{A test at each prescribed level}
Fix $\alpha\in(0,1)$ and take $k=\lceil\log_2(1/\alpha)\rceil$.
Let $\tau=\inf\{t\ge1:B_t=1\}$, with $\inf\varnothing=\infty$.
If $\tau>n$, output zero. Otherwise, all visits from $\tau$ through
$n$ can be reconstructed from the observed bits. Define
\[
 J_n=\min\{j\in\N:\ \text{no }t\in\{\tau,\ldots,n\}
       \text{ has } C_t=(k,j)\text{ and }R_t^{C_t}=1\}.
\]
Only finitely many columns have been visited, so this minimum exists.
Let $E_n$ be the event that $\tau\le n$ and the selected coordinate
$(k,J_n)$ has been visited between $\tau$ and $n$. On $E_n$ output
its state at the last such visit, and otherwise output zero.
This defines $\psi_n^\alpha$ on every observed prefix.

Under a null law, on the underlying probability space, let
$\mathcal G=\sigma(B_t,R_t^c:t\in\mathbb Z,\ c\in I)$.
On $E_n$, let $U_n$ be
the last visit time to $(k,J_n)$. For $j\in\N$ and $s\in\mathbb Z$,
let $E_{n,j,s}$ be the event that $E_n$ occurs, $J_n=j$ and
$T_{U_n}^{(k,j)}=s$. These events are $\mathcal G$-measurable
and partition $E_n$ up to a null set. On $E_{n,j,s}$ the test
outputs $Y_s^{(k,j)}$. By conditional monotone convergence and
independence of the $Y$ array from $\mathcal G$,
\[
 \begin{aligned}
 \Pr(\psi_n^\alpha=1\mid\mathcal G)
 &=\mathbb E\!\left[\sum_{j,s}\mathbf 1_{E_{n,j,s}}Y_s^{(k,j)}
                 \,\middle|\,\mathcal G\right]\\
 &=\sum_{j,s}\mathbf 1_{E_{n,j,s}}
       \mathbb E[Y_s^{(k,j)}\mid\mathcal G]
 =p_k\mathbf 1_{E_n}.
 \end{aligned}
\]
Taking expectations gives $P_\theta(\psi_n^\alpha=1)\le p_k\le\alpha$.

Under any alternative let $j^\star$ be the frozen column in row $k$.
Almost surely $\tau<\infty$. For each $c=(k,j)$ with $j<j^\star$,
the event $\{C_t=c,R_t^c=1\}$ has probability $q_cr_c>0$ and occurs
infinitely often almost surely by ergodicity. Hence all finitely
many earlier columns are eventually excluded. The frozen coordinate
has positive visit probability and never shows a refresh. Almost
surely it is eventually selected, has been visited and yields
output one forever. This proves part~1 of Theorem~\ref{thm:main}.

\section{Controlling all future rejections}
Fix tests as in part~2 and write
\[
 A_{N,M}=\bigcup_{n=N}^M\{\phi_n=1\},\qquad
 A_N=\bigcup_{n\ge N}\{\phi_n=1\}.
\]
For a finite partial assignment $a:F\to D$, $F\subset I$, put
\[
 \Cyl(a)=\{\theta:\theta|_F=a,\quad
                     \theta_c\in\Rr\text{ for every }c\notin F\}.
\]
Thus all unassigned coordinates are ordinary. Extending $a$ by
ordinary values shrinks $\Cyl(a)$. Adding a frozen value changes
the parameter class, so we will keep the assignments nested.

\begin{lemma}\label{lem:baire}
For every $\gamma>0$ there exist $N$ and a finite assignment $a_0$
of ordinary values such that
$\sup_{\theta\in\Cyl(a_0)}P_\theta(A_N)\le\gamma$.
\end{lemma}
\begin{proof}
On $\Theta_0$, the function $P_\theta(A_N)$ is the supremum over
$M\ge N$ of continuous functions $P_\theta(A_{N,M})$. Its sublevel
set at $\gamma$ is closed. These sets cover $\Theta_0$ as $N$ varies,
since $P_\theta(A_N)\downarrow0$ for each null parameter.
By the Baire category theorem one set has nonempty interior in
the Polish space $\Rr^I$. It contains a cylinder $\Cyl(a_0)$.
\end{proof}

A direct mixture bound for freezing a coordinate in row $k$ would
divide the current upper bound by $p_k$. To obtain an additive
error instead, we first find a finite window in which the rejection
probability nearly attains the worst-case probability of any future
rejection. We then choose a coordinate rarely visited in
that window. Even fixing its state at zero preserves nearly all
of the rejection probability, leaving little room for an increase
when its state is fixed at one.

\begin{lemma}[Freezing one coordinate]\label{lem:freeze}
Fix $N$, a finite assignment $a$, a row $k$ with no frozen entry
in $a$, and $\eta>0$. There is a finite extension $b$ of $a$
adding exactly one frozen entry in row $k$ and only ordinary
values elsewhere, with
\[
 \sup_{\theta\in\Cyl(b)}P_\theta(A_N)
 \le \sup_{\theta\in\Cyl(a)}P_\theta(A_N)+\eta.
\]
\end{lemma}
\begin{proof}
Put $s=\sup_{\theta\in\Cyl(a)}P_\theta(A_N)$, $p=p_k$ and
$\delta=p\eta/4$. Choose $\theta^0\in\Cyl(a)$ with
$P_{\theta^0}(A_N)>s-\delta$. Choose $M\ge N$ with
$P_{\theta^0}(A_{N,M})>s-2\delta$. By continuity in the relative
product topology, some finite extension $a'$ of $a$ adding only
ordinary values satisfies
\begin{equation}\label{eq:near}
 P_\theta(A_{N,M})>s-2\delta\qquad(\theta\in\Cyl(a')).
\end{equation}
Choose $c=(k,j)\notin\dom(a')$ with $Mq_c<\delta$. This is possible
since $\sum_{j\ge1}q_{(k,j)}\le1$. Put $b=a'\cup\{(c,\star)\}$.

Fix any $\theta\in\Cyl(b)$ and write $P^1=P_\theta$. Let $P^0$
replace the pair at $c$ by the constant $(0,0)$, leaving all other
sources unchanged. This auxiliary law need not belong to either
hypothesis. Let $P^{(r)}$ replace $c$ by an ordinary coordinate
of rate $r\in\Rr$. Its parameter belongs to $\Cyl(a')\subseteq\Cyl(a)$.
Coupling until the first visit to $c$ and using \eqref{eq:near} gives
\begin{equation}\label{eq:zero}
 P^0(A_N)\ge P^0(A_{N,M})\ge P^{(r)}(A_{N,M})-Mq_c>s-3\delta.
\end{equation}

Put $Q=pP^1+(1-p)P^0$. For any fixed $L$, couple the constant
state at $c$ under $Q$ to the ordinary state at time zero under
$P^{(r)}$, using the same bits and the same remaining coordinates.
Indeed, $Z_0^c$ has law $\Ber(p)$ and is independent of future
refreshes at $c$, the bits and all other coordinates. The records agree through $L$
if no refresh occurs at $c$ in times $1,\ldots,L$. Hence
\[
 d_{\mathrm{TV}}\big((P^{(r)})^{1:L},Q^{1:L}\big)
 \le 1-(1-r)^L\le Lr.
\]
For each fixed $L\ge N$, $P^{(r)}(A_{N,L})\le P^{(r)}(A_N)\le s$.
Taking $r=1/m$ and sending $m\to\infty$ gives
\[
 Q(A_{N,L})=\lim_{m\to\infty}P^{(1/m)}(A_{N,L})\le s.
\]
Now let $L\to\infty$. Combining $Q(A_N)\le s$ with \eqref{eq:zero}
yields
\[
 P^1(A_N)\le\frac{s-(1-p)(s-3\delta)}p
 =s+\frac{3(1-p)\delta}{p}\le s+\frac34\eta<s+\eta.
\]
All choices up to $b$ preceded the choice of $\theta\in\Cyl(b)$,
so this bound holds uniformly on $\Cyl(b)$.
\end{proof}

\begin{proof}[Proof of Theorem~\ref{thm:main}, part~2]
Apply Lemma~\ref{lem:baire} with $\gamma=\varepsilon/2$ and fix
the resulting $N,a_0$. Enumerate $I=\{d_1,d_2,\ldots\}$.
At step $k$, only rows $1,\ldots,k-1$ have frozen entries.
Apply Lemma~\ref{lem:freeze} to $a_{k-1}$ and row $k$ with
$\eta_k=\varepsilon 2^{-k-1}$, obtaining $b_k$.

If $d_k$ is unassigned, extend $b_k$ by assigning rate one to $d_k$.
Call the result $a_k$, taking $a_k=b_k$ if no extension was needed.
Since $\Cyl(a_k)\subseteq\Cyl(b_k)$, induction gives
\[
 \sup_{\theta\in\Cyl(a_k)}P_\theta(A_N)
 \le\frac{\varepsilon}{2}+\sum_{i=1}^k\eta_i\le\varepsilon.
\]

The assignments satisfy $a_{k-1}\subseteq b_k\subseteq a_k$.
Their union $\theta^\star=\bigcup_{k\ge0}a_k$ is a total function
because $d_k\in\dom(a_k)$. Exactly one entry in each row was frozen,
so $\theta^\star\in\Theta_1$. Choose any $\theta^{(k)}\in\Cyl(a_k)$.
Write $F_k=\{d_1,\ldots,d_k\}$. Although
$\theta^\star\notin\Cyl(a_k)$ for every finite $k$,
it agrees with $\theta^{(k)}$ on $F_k$.
For every fixed $M\ge N$, \eqref{eq:couple} gives
\[
 P_{\theta^\star}(A_{N,M})
 \le P_{\theta^{(k)}}(A_{N,M})+M\sum_{c\notin F_k}q_c
 \le \varepsilon+M\sum_{c\notin F_k}q_c.
\]
As $k\to\infty$ the last sum vanishes. Now let $M\to\infty$
and use $A_{N,M}\uparrow A_N$ to obtain \eqref{eq:tail} with
$Q=P_{\theta^\star}$.
\end{proof}

\end{document}